\documentclass{article}

\usepackage{hyperref}
\usepackage{amsmath}
\usepackage{amsthm}
\usepackage{amssymb}
\usepackage[T1]{fontenc}

\newtheorem{theorem}{Theorem}
\newtheorem{proposition}[theorem]{Proposition}
\newtheorem{lemma}[theorem]{Lemma}
\newtheorem{corollary}[theorem]{Corollary}
\title{Diversity embeddings of hypergraphs, minors, and blocks.}
\author{
Casimir Kaminski\\
Department of Mathematics\\
Simon Fraser University\\
Burnaby, British Columbia, Canada\\
\texttt{ckaminsk@sfu.ca}}
\date{December 26, 2026}

\begin{document}

\maketitle

\begin{abstract}
A well-known relationship connects metrics, graphs, low distortion $\ell_1$ embeddings, and efficient approximation algorithms in combinatorial optimization. There is a parallel theory which has been generalized to a larger set of combinatorial optimization problems on both graphs and hypergraphs based on diversities, a type of multi-way metric. We explore the relationship between hypergraph topology and $\ell_1$-embeddability of diversities. Just as every weighted graph induces a shortest path metric on its vertices, every weighted hypergraph induces a hypergraph Steiner diversity on its vertices. Our main result characterizes the class of hypergraphs admitting isometric $\ell_1$ embeddings of their diversities as exactly the class of trees. In addition, low constant distortion bounds are found for cycles, hyperedges, and all 3-point hypergraphs. Furthermore, we prove the worst case distortion of a hypergraph's $\ell_1$ embedding is minor-closed, as well as equal to its highest distortion block.
\end{abstract}

\section{Introduction}
A well known relationship connects metric spaces, graphs, low distortion $\ell_1$ embeddings, and efficient approximation algorithms in combinatorial optimization. Consider sparsest cut: this is the problem of partitioning the vertices of a graph into two groups such that neither group is too small and there are not too many edges between them. Efficient algorithms for finding the sparsest cut in a graph can be obtained from the theory of embedding finite metric spaces into $\ell_1$. In particular, if you can show that a metric space derived from a graph can be embedded in $\ell_1$ with some distortion $C \geq 1$, then there is an efficient approximation algorithm for solving sparsest cut that returns solutions within a factor of $C$ of the optimum \cite{isocycle}. 

The complete $n$-point graph supports every $n$-point metric for some edge weighting. Since all $n$-point metrics can be embedded into $\ell_1$ with distortion $\mathcal{O}(\log n)$ \cite{BOU}, their corresponding polynomial time algorithms for finding the sparsest cut give solutions within $\mathcal{O}(\log n)$ of the optimum. But if for a special class of graphs, the metrics supported on them can be embedded with less distortion, there are efficient algorithms with correspondingly better approximation ratios.

Bryant and Tupper \cite{Tupper} establish a parallel theory which has been extended to a larger set of optimization problems on both graphs and hypergraphs, based on diversities, a type of multi-way metric. Diversities were originally developed to extend the metric tight span theory of \cite{dress85} to multi-way metrics. Similarly to how every graph induces a family of metrics on its vertices, every hypergraph induces a family of diversities on its vertices. The complete $n$-point hypergraph supports every $n$-point diversity for some edge weighting. The best known distortion bound for embedding a general hypergraph in $\ell_1$ is $\mathcal{O}(n)$, and it is not known if this is tight \cite{BT17}. But sparser hypergraphs induce restricted families of diversities with their own distortion bounds and corresponding approximation algorithms, such as diversities defined on graphs (i.e.\ all hyperedges are just edges) which can be embedded with distortion $\mathcal{O}(\log n)$ \cite{Joz}. Our paper furthers this investigation establishing low distortion bounds for trees, hypergraphs consisting of a single hyperedge, cycles and the complete 3-point hypergraph $K_3$.

A diversity is a pair $(X,\delta)$ where $X$ is a set and $\delta$ is a function from the finite subsets of $X$ to $\mathbb R$ satisfying 

\begin{enumerate}
	\item [(D1)] $\delta(A) \geq 0$, and $\delta(A) = 0$ if and only if $|A| \leq 1$.
	\item [(D2)] If $B \neq \emptyset$ then $\delta(A \cup B) + \delta(B \cup C) \geq \delta(A \cup C)$ (the triangle inequality)
\end{enumerate}
for all finite $A,B,C \subseteq X$. We have the diversity $(X, \delta)$ simplifying to the metric space $(X,d)$ on pairs of points where $d(x,y) = \delta(\{x,y\})$. For convenience, we will relax (D1) to allow $\delta(A) = 0$ even if $|A| > 1$.

Recall that a hypergraph $H = (X,E)$ is a set of vertices $X$ and hyperedges $E$ where each hyperedge $e \in E$ is a subset $e \subseteq X$. We may refer to the vertex set of $H$ as $V(H)$, and the edge set of $H$ as $E(H)$. For a subset of edges $F\subseteq E(H)$, we define $H_F$ to be the sub-hypergraph induced by $F$ with vertex set $V(H_F) = V(H)$ and edge set $E(H_F) = F$. We define edge deletion for a subset $F \subseteq E(H)$ to be $H-F = H_{E(H)\setminus F}$ which is the sub-hypergraph induced by $E(H) \setminus F$. For a subset of vertices $ Y \subseteq V(H)$, the sub-hypergraph induced by $Y$ is defined as $H[Y] = (Y,E_Y)$ where $E_Y = \{e \in E(H) \mid e \subseteq Y\}$. We define vertex deletion for a subset $Y \subseteq V(H)$ to be $H-Y = H[V(H)\setminus Y]$. When $H$ is a weighted hypergraph with weight function $w \colon E \to \mathbb R^{\geq 0}$, we may write $H=(X,E,w)$. In this paper, we only consider finite hypergraphs.

Bryant and Tupper \cite{Tupper} provide several examples of diversities. Our focus is the $\ell_1$ and Hypergraph Steiner diversities:
\begin{enumerate}
	\item $\ell_1$ diversity. Let $\ell_1^m$ denote the diversity $(\mathbb R^m, \delta_1)$, where 
	\begin{equation*}
		\delta_1(A) = \sum_i \max_{a,b}\{|a_i-b_i| : a,b \in A\}
	\end{equation*}
	
	for all finite $A \subseteq \mathbb R^m$. Restricting $\delta_1$ to pairs of points yields $\delta_1(\{x,y\}) = d_1(x,y) = \sum_i |x_i-y_i|$, the $\ell_1$ metric.
	
	\item Hypergraph Steiner diversity. Let $H = (X,E)$ be a connected hypergraph and let $w \colon E \to \mathbb R^{\geq 0}$ be a non-negative weight function. Given $A \subseteq X$ let $\delta(A)$ denote the minimum of $w(E') := \sum_{e\in E'} w(e)$ over all subsets $E' \subseteq E$ such that the sub-hypergraph induced by $E'$ is connected and includes $A$. Then $(X,\delta)$ is a diversity. In the case that $H$ is a graph, restricting $\delta$ to pairs of vertices yields $\delta(\{x,y\}) = d(x,y)$, the shortest path metric.
\end{enumerate}

Just as the shortest path metric $d$ on a graph $G=(V,E,w)$ is the unique maximal metric that satisfies $d(u,v) \leq w(\{u,v\})$ for all $\{u,v\} \in E$, the hypergraph Steiner diversity $\delta$ on a hypergraph $H=(X,E,w)$ is the unique maximal diversity satisfying $\delta(A) \leq w(A)$ for all $A \in E$ (see Theorem 3 in \cite{Tupper}).

To concisely state our main results, we need some notation which is introduced in \cite{GNRS}. We say a metric $\mu$ is supported on $G = (V,E)$ if it is the shortest path metric of $G$ for some set of non-negative weights $C_e$ for $e \in E$. For any metric $\mu$ on $V$ we define $c_1(\mu)$ to be the minimal distortion between $\mu$ and an $\ell_1$ embeddable metric on $V$. For any graph $G$ we define $c_1(G)$ to be the maximum of $c_1(\mu)$ over all metrics supported on $G$.

Bryant and Tupper \cite{Tupper} introduce analogous concepts for hypergraphs and diversities. Given a hypergraph $H=(X,E)$, a diversity $(X,\delta)$ is supported on $H$ if it is the hypergraph Steiner diversity of $H$ with respect to some non-negative edge weights $w \colon E \to \mathbb R^{\geq 0}$. For any diversity $\delta$ on $X$, we define $k_1(\delta)$ to be the minimal distortion between $\delta$ and an $\ell_1$ embeddable diversity on $X$. For any hypergraph $H$ we define $k_1(H)$ to be the maximum of $k_1(\delta)$ over all diversities $\delta$ supported on $H$. 

The structure of this paper is as follows: We establish low distortion $\ell_1$ embeddings for the following hypergraphs:
\begin{itemize}
	\item Trees: $k_1(H)=1$ if and only if $H$ is a tree (Section \ref{sec:iso})
	\item Cycles: $k_1(C_n) \leq 2$ (Section \ref{sec:cycle})
	\item Hyperedges: $k_1(E_n) < 2$ (Section \ref{sec:hyper})
	\item All 3-point hypergraphs (Section \ref{sec:3points})
\end{itemize}
Here by the class of trees we mean the class of graphs, which also happen to be hypergraphs, that are trees. We refer to cycles similarly where $C_n$ is the cycle graph of length $n \geq 3$. We denote $E_n$ to be the hypergraph consisting of a single hyperedge with $n$ vertices.

Furthermore, we have the following results for diversities and hypergraphs which extend the metric results:
\begin{enumerate}
	\item The distortion of a hypergraph's $\ell_1$-embedding is minor-closed (Section \ref{sec:minor})
	\item The distortion of a hypergraph's $\ell_1$-embedding is the distortion of its highest-distortion block (Section \ref{sec:Block})
\end{enumerate}

\section{Background and Preliminaries}

In this section, we introduce some basic definitions and results on diversities and $\ell_1$ embeddability first shown by Bryant and Tupper \cite{BT12, Tupper}. In particular, we recall the characterization of finite $\ell_1$ embeddable diversities in terms of split diversities and several useful inequalities which we will use throughout the paper.

Bryant and Tupper \cite{BT12} show we can equivalently define a diversity $(X,\delta)$ by replacing (D1) and (D2) with another set of axioms

\begin{enumerate}
	\item [(D1)] $\delta(A) \geq 0$, and $\delta(A) = 0$ if and only if $|A| \leq 1$.
	\item [(D3)] $A \subseteq B$ implies $\delta(A) \leq \delta(B)$. (monotonicity)
	\item [(D4)] $A \cap B \neq \emptyset$ implies $\delta(A \cup B) \leq \delta(A) + \delta(B)$. (subadditivity)
\end{enumerate}
Just as before, we relax (D1) to allow $\delta(A) = 0$ even if $|A| > 1$.

We define embeddings and distortions for diversities in the same way as for metric spaces. Let $(X_1,\delta_1)$ and $(X_2,\delta_2)$ be two diversities and suppose $c \geq 1$. A map $\phi \colon X_1 \to X_2$ has distortion $c$ if there is $c_1,c_2 > 0$ such that $c=c_1c_2$ and
\begin{equation*}
	\frac{1}{c_1} \delta_1(A) \leq \delta_2(\phi(A)) \leq c_2 \delta_1(A)
\end{equation*}
for all finite $A \subseteq X_1$.  We say $\phi$ is an isometric embedding if it has distortion $1$. We say $\phi$ has contraction $c_1$ and expansion $c_2$.

\subsection{Finite $\ell_1$-embeddable diversities}
We say a diversity $(X,\delta)$ is finite if $X$ is finite. For $U, V \subseteq X$ we say $U|V$ is a split of $X$ if $U \cap V = \emptyset$ and $U \cup V = X$. Then the corresponding split diversity of $(X,\delta)$ is defined

\begin{center}
	$\delta_{U|V}(A) = 
	\begin{cases} 
		1 & \text{if } A\cap U \neq \emptyset \text{ and } A\cap V \neq \emptyset \\ 
		0 & \text{otherwise}
	\end{cases}$
\end{center}

The following proposition is part of Proposition 9 in \cite{Tupper}.
\begin{proposition}\label{lincombo}
	Suppose $(X,\delta)$ is a diversity and $X$ is finite. Then $(X,\delta)$ is $\ell_1$-embeddable if and only if $(X,\delta)$ is a non-negative linear combination of split diversities.
\end{proposition}

It can be shown all metrics supported on trees are $\ell_1$-embeddable by writing them as a linear combination of split metrics. We will see in Lemma \ref{lemma2} that Proposition \ref{lincombo} will give us an analogous proof for diversities supported on trees.

Propositions \ref{prop0} and \ref{props0} are restatements of Propositions 11 and 5 in \cite{Tupper} respectively.
\begin{proposition}\label{prop0}
	A finite diversity $(X,\delta)$ is $\ell_1$-embeddable if and only if it satisfies
	\begin{equation}\label{eq1}
		\delta(A) = \sum_{B \subseteq A}(-1)^{|B|}\delta(B)
	\end{equation}
	for all $A \subseteq X$ and
	\begin{equation}
		\sum_{B:A \subseteq B} (-1)^{|A|-|B|+1} \delta(B) \geq 0
	\end{equation}
	for all $A \subseteq X$, such that $\emptyset \neq A \neq X$.
\end{proposition}

\begin{proposition}\label{props0}
	Let $(X,\delta)$ be $\ell_1$-embeddable and let $A_1,\dots,A_n$ be finite subsets of $X$ with union $A$. Then
	\begin{equation}
		\delta(A) \leq \frac{1}{2}(\delta(A_1 \cup A_2)+\delta(A_2 \cup A_3) + \dots + \delta(A_n \cup A_1))
	\end{equation}
\end{proposition}
A useful implication of Proposition \ref{prop0} is the following identity for $\ell_1$ diversities on 3-points.

\begin{lemma}\label{lemma4}
	Suppose $X=\{a,b,c\}$ and $(X,\delta)$ is an $\ell_1$ embeddable diversity. Then
	\begin{equation}\label{eq3}
		\delta(X) = \frac{\alpha + \beta + \gamma}{2}
	\end{equation}
	
	Where $\alpha = \delta(\{a,b\}), \beta = \delta(\{a,c\}), \gamma = \delta(\{b,c\})$.
\end{lemma}

\begin{proof}
	We only need to directly compute the identity \[ 
	\delta(X) = \sum_{B \subseteq X}(-1)^{|B|}\delta(B) \text{ by Proposition \ref{prop0}}. 
	\] 
	The subsets of $X$ are $B_1 = \emptyset$, $B_2 = \{a\}$, $B_3 = \{b\}$, $B_4 = \{c\}$, $B_5 = \{a,b\}$, $B_6 = \{a,c\}$, $B_7 = \{b,c\}$ and $B_8 = X$. And so we have 
	
	\begin{align*}
		\delta(X) &= \sum_{i=1}^4(-1)^{|B_i|}\delta(B_i) + \sum_{i=5}^7(-1)^{|B_i|}\delta(B_i) + (-1)^{|B_8|}\delta(B_8) \\
		&= \alpha + \beta + \gamma - \delta(X).
	\end{align*}
	
	With some rearrangement the conclusion follows.
\end{proof}

\section{$\ell_1$ embeddable hypergraphs}\label{sec:iso}

In this section we show the class of hypergraphs whose diversities are isometrically $\ell_1$ embeddable is exactly the class of trees. Recall that a finite diversity is $\ell_1$ embeddable if it can be written as a non-negative linear combination of split diversities. So our goal in Lemma \ref{lemma2} is to show the diversity supported on any tree can be written as a non-negative, linear combination of split diversities.

\begin{lemma}\label{lemma2}
	$k_1(H)=1$ whenever $H$ is a tree.
\end{lemma}

\begin{proof}
	Let $H=(X,E)$ be a tree with non-negative edge weights $w \colon E \to \mathbb R^{\geq 0}$. Every $e \in E$ induces a split $U_e|V_e$ which divides the tree into two connected components. Given $A \subseteq X$, let $F_A$ be the set of all edges lying on the path between some $x,y \in A$. Since \\
	
	$\begin{aligned}
		e \in F_A &\iff \text{deleting } e \text{ disconnects some } x,y \in A \\
		&\iff \exists x,y \in A \text{ on opposite sides of the split induced by } e\\
		&\iff \delta_{U_e|V_e}(A) = 1,
	\end{aligned}$ \\
	
	it follows that $\delta(A) = \sum_{e \in F_A} w(e) = \sum_{e\in E} w(e) \delta_{U_e|V_e}(A)$. 
\end{proof}

Let $(X,\delta)$ be a diversity and $Y \subseteq X$. Then we say $(Y,\delta)$ is the diversity induced by $(X,\delta)$ where $\delta$ is restricted to finite subsets of $Y$.

\begin{lemma}\label{embed} 
	If $\phi$ embeds $(X_1,\delta_1)$ into $(X_2,\delta_2)$ with distortion $c=c_1c_2$ and $Y \subseteq X_1$, then $\phi$ embeds $(Y, \delta_1)$ into $(\phi(Y), \delta_2)$ with distortion no larger than $c$.
\end{lemma}

\begin{proof} 
	Let $A$ be a finite subset of $Y$. It follows by definition that
\[
		\frac{1}{c_1} \delta_1(A) \leq \delta_2(\phi(A)) \leq c_2 \delta_1(A),
\]
as desired.
\end{proof}

\begin{lemma}\label{lemma1} 
	For connected hypergraphs $H$ and $G$ with $V(H) \subseteq V(G)$ and $E(H) \subseteq E(G)$, we have $k_1(H) \leq k_1(G)$.
\end{lemma}

\begin{proof}
	Suppose we have edges $E(H) = \{e_1,\dots,e_n\}$ with weights \[w(e_1),w(e_2),\dots,w(e_n) \in \mathbb R^{\geq 0}.\] We choose $w(e) = \sum_{i=1}^n w(e_i)+1$ for each $e \in E(G) \setminus E(H)$. Notice now that for any subset of vertices $Y \subseteq V(H)$, the weight of any edge set that covers $Y$ and uses edges only in $E(H)$ will be smaller than the weight of any cover that does have an edge in $E(G) \setminus E(H)$. It follows that $H$ has the same diversity as $G$ when restricted to subsets of $V(H)$. We have just shown that every diversity $\delta_{H}$ supported on $H$ is induced by some diversity $\delta_G$ supported on $G$, and from Lemma \ref{embed} we have $k_1(\delta_{H}) \leq k_1(\delta_G)$. Since this holds for all $\delta_{H}$, $k_1(H) \leq k_1(G)$ follows.
\end{proof}

Our next proposition states that the diversity supported on any hyperedge of size larger than 2 has no isometric $\ell_1$ embedding. Recall that we denote $E_n$ to be the hypergraph consisting of a single hyperedge with $n$ vertices.

\begin{proposition}\label{prop1}
	$k_1(E_n) > 1$ for all $n \geq 3$. 
\end{proposition}

\begin{proof}
	Suppose we have a weighted hypergraph $E_n = \{X,E,w\}$ consisting only of a single hyperedge $e \in E$ and that $w(e)>0$. Consider $A=\{a,b,c\} \subseteq X$. Then from Lemma \ref{lemma4} it follows $(X,\delta)$ is $\ell_1$ embeddable only if $\delta(A) = \frac{3w(e)}{2}$. But we have $\delta(A) = w(e) \neq \frac{3w(e)}{2}$.
\end{proof}

Note that the if direction in Proposition \ref{prop2} is just a corollary of Lemma \ref{lemma2} since a cycle is isometric to a tree whenever one of the edge weights is large enough so that it is never used in the diversity. And so these types of cycles are $\ell_1$ embeddable.

\begin{proposition}\label{prop2}
	The diversity supported on $C_n = (X,E,w)$ is $\ell_1$ embeddable if and only if $w(e) \geq \frac{1}{2}\sum_{i=1}^nw(e_i)$ for some $e \in E$.
\end{proposition}

\begin{proof} 
	For the only if direction suppose we have $w(e) < \frac{1}{2}\sum_{i=1}^nw(e_i)$ for all $e \in E$. For a contradiction, suppose $C_n$ is $\ell_1$ embeddable. Then since $X = \{x_1\}\cup \{x_2\}\cup ... \cup \{x_n\}$, the following inequality holds by Proposition \ref{props0}:  
	
	\begin{equation}\label{eqs4} 
	\delta(X) \leq \frac{1}{2}(\delta(\{x_1\}\cup\{x_2\}) + \delta(\{x_2\} \cup \{x_3\}) + ... + \delta(\{x_n\} \cup \{x_1\})).
	\end{equation}
	
	But for our cycle we have on the left
	\begin{equation}\label{eqs5} 
		\delta(X) = \sum_{i=1}^nw(e_i) - \max_{e\in E}w(e). 
	\end{equation}
	And on the right
	\begin{equation}\label{eqs6} 
		\frac{1}{2}(\delta(\{x_1\}\cup\{x_2\}) + \delta(\{x_2\} \cup \{x_3\}) + ... + \delta(\{x_n\} \cup \{x_1\})) = \frac{1}{2} \sum_{i=1}^n w(e_i). 
	\end{equation}
	
	So if (\ref{eqs4}) holds, then (\ref{eqs5}) and (\ref{eqs6}) imply $\frac{1}{2}\sum_{i=1}^n w(e_i) \leq \max_{e\in E} w(e)$. But then there is some $e \in E$ such that $w(e) \geq \frac{1}{2}\sum_{i=1}^n w(e_i)$ contradicting our supposition.
	
	For the if direction let there be some $e \in E$ such that $w(e) \geq \frac{1}{2} \sum_{i=1}^n w(e_i)$. But then $C_n - e$ is a tree with the same diversity as $C_n$. Since the diversity on any tree is $\ell_1$ embeddable by Lemma \ref{lemma2}, so is $C_n$.
\end{proof}

By setting the weight of every edge in $C_n$ to $w(e)=1$, it is immediate from proposition \ref{prop2} that $k_1(C_n)>1$.

\begin{theorem}\label{thm2} $k_1(H)=1$ if and only if $H$ is a tree.
\end{theorem}

\begin{proof}
	For the only if direction, assume $H=(X,E)$ is connected, but isn't a tree. Then $H$ either has an edge containing three or more vertices, or a cycle. First assume $H$ contains a hyperedge $E_n$ with $n \geq 3$. Since $k_1(E_n)>1$ by Proposition \ref{prop1}, $k_1(H)>1$ by Lemma \ref{lemma1}. Now suppose $H$ contains a cycle with edge set $C \subseteq E$. Then $k_1(H_C)>1$ by Proposition \ref{prop2}, so $k_1(H)>1$ by Lemma \ref{lemma1}. 
	
	The if direction is just Lemma \ref{lemma2}.
\end{proof}

In Section \ref{sec:minor} we show how Theorem \ref{thm2} can be restated as a hypergraph $H$ satisfies $k_1(H)=1$ if and only if $H$ excludes $C_3$ and $E_n$ as minors for all $n \geq 3$. This is analogous to Proposition 3.1 in \cite{GNRS}, which states that a graph $G$ satisfies $c_1(G)=1$ if and only if $G$ excludes $K_{2,3}$ as a minor. The proof of this characterization combines several results. Diestel \cite{diestel1997} showed that every $K_{2,3}$ free graph has blocks which are either outerplanar or isomorphic to $K_4$. Okamura and Seymour \cite{OS} show $c_1(G)=1$ whenever $G$ is outerplanar, while Deza and Laurent \cite{DL} establish $c_1(K_4)=1$ for the complete graph $K_4$, and they show the converse implication, namely that if $c_1(G)=1$ then $G$ contains no $K_{2,3}$ minor.

\section{Hypergraph Minors}\label{sec:minor}

In the case of graphs, $H \preceq G$ (i.e.\ $H$ is a minor of $G$) if $H$ can be obtained from $G$ with a sequence of vertex deletion, edge deletion and edge contraction. Using the graph minor relation, it can be shown that $H \preceq G \implies c_1(H) \leq c_1(G)$ (See Theorem 12.5.2 in \cite{diestel1997}). Our Proposition \ref{props3} shows the analogous property holds for hypergraphs and diversities. We first introduce the following notion of hypergraph minors \cite{steiner}.

Let $G$ and $H$ be hypergraphs. We say that \(H\) is a minor of \(G\), denoted \(H \preceq G\), if \(H\) is isomorphic to a hypergraph that can be obtained from \(G\) by a finite sequence of the following operations:
\begin{enumerate}
    \item \textbf{Hyperedge deletion:} Deleting an edge $e$ from $G$. Recall this is $G-e = (V(G),E(G)\setminus \{e\})$.
    \item \textbf{Vertex deletion:} Deleting a vertex $v$ from $G$ and all edges incident to it. This is $G - v = (V(G) \setminus \{v\}, \{e \in E(G) \mid v \notin e\})$ which is equivalent to the hypergraph induced by $V(G) \setminus \{v\}$.
    \item \textbf{Hyperedge contraction:} Contracting a hyperedge (i.e., identifying all vertices contained in the hyperedge and removing loops or parallel hyperedges created by this process afterwards). 
\end{enumerate}
    
More formally, we have the following description of hyperedge contraction. Let $e \in E(G)$ be given. Choose any $v \in e$ to be our contraction vertex. Define a map
\[\phi : V(G) \to (V(G) \setminus e) \cup \{v\}\] as follows: 

    \begin{center}
    	$\phi(x) = 
    	\begin{cases} 
    		x & \text{if } x \in V(G)\setminus e \\ 
    		v & \text{if } x \in e
    	\end{cases}$
    \end{center}
    
We may now define the new hypergraph $H$ obtained by contracting $e$ in $G$ as having vertex-set 
\[V(H) = (V(G) \setminus e) \cup \{v\}\]
and edge-set
\[E(H) = \{ \phi(f) \mid f \in E(G), \, f \not\subseteq e \}.\]

With this choice of minor operations we prove Proposition \ref{props3}.

\begin{proposition}\label{props3}
	Given connected hypergraphs $H$ and $G$,  $H \preceq G \implies k_1(H) \leq k_1(G)$.
\end{proposition}

\begin{proof}
We proceed by showing that $k_1$ is reduced for each hypergraph operation. Hyperedge deletion and vertex deletion are both immediate from Lemma \ref{lemma1}. Now suppose $H$ is obtained from $G$ by contracting a hyperedge $e$. Let $\phi: V(G)\to V(H)$ be the contraction map identifying all vertices of $e$ to a single vertex. Let $\delta_H$ be any diversity supported on $H$, induced by edge weights $w_H:E(H)\to \mathbb R^{\ge0}$. We define edge weights on $G$ as follows.
    \begin{center}
    	$w_G(f) = 
    	\begin{cases} 
    		0 & \text{if } f \subseteq e \\ 
    		w_H(\phi(f)) & \text{if } f \nsubseteq e
    	\end{cases}$
    \end{center}
Let $\delta_G$ denote the induced diversity on $G$. Since the contracted edge contributes no weight to any cover that uses it, it follows for any $A\subseteq V(H)$ that $\delta_H(A) = \delta_G(A)$. We conclude from Lemma \ref{embed} that $k_1(H)\leq k_1(G)$.
\end{proof}

We we say a graph or hypergraph $H$ is $G$ free if $G$ can't be obtained as a minor of $H$. With this in mind Theorem \ref{thm2} can be restated as $k_1(H) = 1$ if and only if $H$ is $C_3$-free and $E_n$-free for all $n \geq 3$. 

\textbf{Remark:} It is well known that the graph minor relation forms a well-quasi-ordering. This means for any infinite sequence of graphs, some graph in that sequence must be a minor of a graph that occurs later. It is shown this implies every minor-closed family of graphs $\mathcal F$ can be characterized by a finite set of forbidden minors $\mathcal G$ meaning $\mathcal F$ is the set of all graphs which excludes as a minor every graph in $\mathcal G$ \cite{RS}. The hypergraph minor relation does not give us a well-quasi-ordering. Consider the class of hypergraphs which are graph theoretic trees. It is defined by the class of hypergraphs excluding all cycles and hyperedges as minors. Since $C_3$ is a minor of every cycle of length greater than 3, we exclude all cycles by excluding $C_3$. With hyperedges the situation is different: $E_n$ is not a minor of $E_{n+1}$ for any $n \geq 3$. So there is no finite set of forbidden minors as we're forced to exclude infinitely many hyperedges. This also shows us this definition of hypergraph minor does not give us a well-quasi-ordering.

\section{Low distortion hypergraph families}

 \subsection{Hyperedges}\label{sec:hyper}
 A diversity $(X,\delta)$ is defined as symmetric if $\delta(A) = \delta(A')$ for all finite subsets $A,A'$ of $X$ such that $|A|=|A'|$. We can see from this definition that the diversity induced by a hypergraph with a single hyperedge is symmetric. And Theorem 11 in \cite{symmetricpaper}, states that every finite symmetric diversity can be embedded in $L_1$ with constant distortion. So just like in the cycle case, we expect to find some way to embed a hypergraph with a single hyperedge, which we denote as $E_n$, into $\ell_1$ with constant distortion (but possibly large dimensions). It turns out this distortion is less than 2.
 
 \begin{proposition}\label{prop3}
 	Any $\ell_1$ embedding $\phi$ of $E_n = (X,E,w)$ with edge weight $w$ strictly positive, has distortion
 	\begin{equation*}
 		c = \frac{\delta_1(\phi(X))}{\min\limits_{x,y \in X} \delta_1(\phi(\{x,y\}))}.
 	\end{equation*} 
 \end{proposition}
 
 \begin{proof}
 	There is only one edge $e \in E$ with $w(e)>0$. We want to find $c=c_1c_2$ with $c_1,c_2>0$ as small as possible so that
 	\begin{equation*}
 		\frac{\delta(A)}{c_1} \leq \delta_1(\phi(A)) \leq c_2 \delta(A)
 	\end{equation*}
 	for each $A \subseteq X$. Since $\delta(A) = w(e)$ for all $|A| \geq 2$, we only need to find $c_1,c_2>0$ as small as possible such that the following inequality holds
 	
 	\begin{equation*}
 		\frac{w(e)}{c_1} \leq \delta_1(\phi(A)) \leq c_2 w(e).
 	\end{equation*}

 	From this, we find $c_1 \geq \frac{w(e)}{\delta_1(\phi(A))}$ implies $c_1 = \frac{w(e)}{\min_{x,y\in X} \delta_1(\phi(\{x,y\}))}$. Similarly, $c_2 \geq \frac{\delta_1(\phi(A))}{w(e)}$ implies $c_2 =  \frac{\delta_1(\phi(X))}{w(e)}$. Thus $c = \frac{\delta_1(\phi(X))}{\min\limits_{x,y \in X} \delta_1(\phi(\{x,y\}))}$.
 \end{proof}
 
 To help us bound $k_1(E_n)$, we need to introduce Hadamard matrices. Following Definition 2.21 in \cite{hadamard}, a Hadamard matrix of order $m$ is an $m \times m$ ($m \geq 2$) matrix $H$ whose entries belong to the set $\{-1,1\}$ such that $H^TH = mI$.  So Hadamard matrices have orthogonal rows implying each pair of rows has matching entries in exactly half of their columns. We can construct Hadamard matrices for any power of 2 by defining 
 
 \begin{center}
 	$H_2 = \begin{pmatrix} 1 & 1 \\ 1 & -1 \end{pmatrix}$, \quad $H_{2^m}= \begin{pmatrix} H_{2^{m-1}} & H_{2^{m-1}} \\ H_{2^{m-1}} & -H_{2^{m-1}} \end{pmatrix}$.
 \end{center} 
Notice by constructing Hadamard matrices in this way, the first column will consist of only 1s. It will follow from applying Proposition \ref{prop3} that for any $E_n$ there will be a large enough Hadamard matrix such that by viewing its rows as vectors in $\mathbb R^k$ with the $\ell_1$ diversity, you can map the vertices in the hypergraph to rows in the matrix to obtain an embedding. 
 
 \begin{theorem}\label{hedge}
 	For any hyperedge, $k_1(E_n) < 2$.
 \end{theorem}
 
 \begin{proof}
 	Let $E_n = \{X,E\}$ be a hyperedge with $n$ vertices and positive edge weighting. Let $2^m$ be the smallest power of 2 which is greater than or equal to $n$. Define $\phi$ to map the $i$th vertex in $X$ to the $i$th row in the Hadamard matrix $H_{2^m}$. Then by Proposition $\ref{prop3}$, $\phi$ has distortion
 	
 	\begin{equation*}
 		c = \frac{\delta_1(\phi(X))}{\min\limits_{x,y \in X} \delta_1(\phi(\{x,y\}))}.
 	\end{equation*}
 	
 	Since each entry in $H_{2^m}$ is a $1$ or $-1$ with the first column being entirely 1s, 
 	\begin{equation*}
 		\delta_1(\phi(X)) \leq (2^m-1)(1- (-1)) = 2^{m+1} - 2.
 	\end{equation*}
 	
 	And since each row has matching entries in exactly half their columns, it follows each row has mismatched entries in exactly half their columns each contributing 2 to the $\ell_1$ distance. So
 	\begin{equation*}
 		\min_{x,y \in X} \delta_1(\phi(\{x,y\})) = (1-(-1))2^{m-1}=2^m.
 	\end{equation*}
 	
 	And so we conclude
 	\begin{equation*}
 		c \leq \frac{2^{m+1}-2}{2^m} < 2.
 	\end{equation*}
 \end{proof}
 
 Notice that $k_1(E_n) \leq k_1(E_{n+1})$ for all $n \geq 3$ follows from Lemma \ref{embed}. So the worst case distortion of all hyperedges is bounded below by $k_1(E_3)$. Next, we precisely determine $k_1(E_3)$ in Proposition \ref{k1E3}.
 
 \begin{proposition}\label{k1E3}
 	$k_1(E_3)=\frac{3}{2}$
 \end{proposition}
 \begin{proof}
 	Suppose we have a hyperedge with vertices $X=\{a,b,c\}$. Then it follows from Proposition \ref{prop3} that $k_1(E_3)$ is the minimum over all 3-point $\ell_1$ diversities $(X,\delta_1)$ of the fraction \[\frac{\delta_1(X)}{\min_{x,y \in X} \delta_1(\{x,y)\}}.\] So we have the identity
 	\begin{equation}\label{eq4}
 		k_1(E_3) = \min_{\text{$(X,\delta_1)$}}\frac{\delta_1(X)}{\min_{x,y \in X} \delta_1(\{x,y\})}
 	\end{equation}
 	
 	From Lemma \ref{lemma4} we have \[\delta_1(X) = \frac{\alpha + \beta + \gamma}{2}.\] Without loss of generality we may assume $\alpha \leq \beta \leq \gamma$ so that (\ref{eq4}) becomes
 	
 	\begin{equation}\label{eq5}
 		k_1(E_3) = \min_{\text{$(X,\delta_1)$}} \frac{\alpha + \beta + \gamma}{2\alpha}
 	\end{equation}
 	
 	Since this minimum is achieved when $\alpha=\beta=\gamma$, (\ref{eq5}) becomes \[k_1(E_3)=\frac{3}{2}.\]
 \end{proof}
 
 So we have just shown that $k_1(E_3) = \frac{3}{2}$ and $k_1(E_n) < 2$ for all $n \geq 2$. We can summarize these bounds for hyperedges with the chain \[\frac{3}{2} = k_1(E_3) \leq k_1(E_4) \leq \dots \leq k_1(E_n) < 2 \] which holds for all $n \geq 3$.
 
 \subsection{3-point embeddings}\label{sec:3points}
 
 Here we characterize the worst case $\ell_1$ embedding of every 3-point hypergraph. Since only connected hypergraphs support diversities there are only 6 hypergraphs to consider. First we show $k_1(K_3) = \frac{3}{2}$, where $K_3$ denotes the complete 3-point hypergraph. In fact we have already have that $k_1(K_3) \geq \frac{3}{2}$ since it is immediate from $E_3 \preceq K_3$ and $k_1(E_3) = \frac{3}{2}$. So all that is left is to show $k_1(K_3) \leq \frac{3}{2}$.
 
 \begin{proposition}\label{3point}
 	$k_1(K_3) = \frac{3}{2}$.
 \end{proposition}
 
 \begin{proof}
 	Suppose we have $K_3$ with vertices $X = \{a,b,c\}$ and a diversity $\delta$ supported on $K_3$. Let $\alpha = \delta(\{a,b\}), \beta = \delta(\{a,c\}), \gamma = \delta(\{b,c\})$, $\mu = \delta(X)$. Since every 3-point metric space is isometrically $\ell_1$ embeddable, it follows from Lemma \ref{lemma4} that we only need to bound
 	
 	\begin{equation}\label{eqrecip}
 	\frac{\delta_1(X)}{\mu} = \frac{\alpha+\beta+\gamma}{2\mu}
 	\end{equation}
 	and its reciprocal to bound the worst case distortion. Without loss of generality assume 
 	\begin{equation}\label{eq9}
 		\alpha \leq \beta \leq \gamma.
 	\end{equation}
 	By monotonicity we get 
 	\begin{equation}\label{eq10}
 		\gamma \leq \mu.
 	\end{equation}
 	And by subadditivity 
 	\begin{equation}\label{eq11}
 		\mu \leq \alpha + \beta.
 	\end{equation} 
 	Then by applying (\ref{eq9}), (\ref{eq10}) and (\ref{eq11}) we find 
 	\[
 	\frac{\alpha + \beta + \gamma}{2\mu} \leq \frac{\alpha + \beta + \gamma}{2\gamma} \leq \frac{3\gamma}{2\gamma} = \frac{3}{2}
 	\]
 	as well as
 	\[
 	\frac{2\mu}{\alpha + \beta + \gamma} \leq \frac{2(\alpha + \beta)}{\alpha + \beta + \gamma} \leq \frac{2(\alpha + \beta)}{\frac{3}{2}(\alpha + \beta)} = \frac{4}{3}.
 	\]
 	And since one reciprocal being greater than one would imply the other is less than one, the worst possible distortion must be $\frac{3}{2}$; that is, $k_1(K_3) \leq \frac{3}{2}$. Finally, we already established $\frac{3}{2} \leq k_1(K_3)$, so the conclusion follows.

 \end{proof}
 
 Next, we show $k_1(C_3) \leq \frac{4}{3}$ with similar steps as used in Proposition \ref{3point}. Furthermore, we can show that for $\delta$ supported on the unit weighted cycle $C_3$ we have $k_1(\delta) \geq \frac{4}{3}$ implying $k_1(C_3) \geq \frac{4}{3}$, and so we conclude $k_1(C_3)=\frac{4}{3}$.
 
 \begin{proposition}\label{3cycle}
 	$k_1(C_3) = \frac{4}{3}$.
 \end{proposition}
 
 \begin{proof}
First we show $k_1(C_3) \leq \frac{4}{3}$. Suppose we have $C_3$ with vertices $X = \{a,b,c\}$ and some diversity $\delta$ supported on $C_3$. Let $\alpha = \delta(\{a,b\}), \beta = \delta(\{a,c\}), \gamma = \delta(\{b,c\})$, $\mu = \delta(X)$. Repeating steps from Proposition $\ref{3point}$ we bound
 	
 	\begin{equation}\label{eqrecip2}
 	\frac{\delta_1(X)}{\mu} = \frac{\alpha+\beta+\gamma}{2\mu}
 	\end{equation}
 	and its reciprocal to bound the worst case distortion. Without loss of generality assume 
 	\begin{equation}\label{eq92}
 		\alpha \leq \beta \leq \gamma.
 	\end{equation}
 	By monotonicity we get 
 	\begin{equation}\label{eq102}
 		\gamma \leq \mu.
 	\end{equation}
 	And since the minimum weight connected cover of $C_3$ is just the sum of its two smallest edges,
 	\begin{equation}\label{eq112}
 		\mu = \alpha + \beta.
 	\end{equation} 
 	Then by applying (\ref{eq92}), (\ref{eq102}) and (\ref{eq112}) we find 
 	\[
 	\frac{\alpha + \beta + \gamma}{2\mu} = \frac{\mu + \gamma}{2\mu} \leq \frac{2\mu}{2\mu} = 1
 	\]
 	as well as
 	\[
 	\frac{2\mu}{\alpha + \beta + \gamma} \leq \frac{2(\alpha + \beta)}{\alpha + \beta + \gamma} \leq \frac{2(\alpha + \beta)}{\frac{3}{2}(\alpha + \beta)} = \frac{4}{3}.
 	\]
 	It follows $k_1(C_3) \leq \frac{4}{3}$.

Finally, we show $k_1(C_3) \geq \frac{4}{3}$. We now let $\delta$ be supported on the unit weighted $C_3$ with vertices $X = \{a,b,c\}$. Let $\alpha = \delta_1(\{a,b\}), \beta = \delta_1(\{a,c\}), \gamma = \delta_1(\{b,c\})$, $\mu = \delta_1(X)$. Without loss of generality assume $\alpha \leq \beta \leq \gamma$. Recall from Lemma \ref{lemma4} we have \[\mu = \frac{\alpha + \beta + \gamma}{2}.\] To bound $k_1(\delta)$ we bound $c=c_1c_2$ where 
 	
 	\begin{equation}
 		c_1 = \max_{A \subseteq X}\frac{\delta(A)}{\delta_1(A)}\text{, } c_2 = \max_{A \subseteq X} \frac{\delta_1(A)}{\delta(A)}.
 	\end{equation}
 
    Note that 
    
    \begin{center}
    	$\delta(A) = 
    	\begin{cases} 
    		2 & \text{if } |A| = 3 \\ 
    		1 & \text{if } |A| = 2.
    	\end{cases}$
    \end{center}
    So $c_1 = \max \{\frac{1}{\alpha}, \frac{2}{\mu}\}$ and $c_2 = \max\{\gamma, \frac{\mu}{2}\}$. Since $c_1 \geq \frac{2}{\mu}$ and $c_2 \geq \gamma$ it follows that 
     \[c \geq \frac{2}{\mu}\gamma \geq \frac{4\gamma}{\alpha + \beta + \gamma} \geq \frac{4\gamma}{3\gamma} \geq \frac{4}{3}.\]
 \end{proof}
 
 Note that we already have for the path on 3-points, $k_1(P_3) = 1$ from Theorem \ref{thm2}. So there are only two remaining hypergraphs to characterize. There is $H_1=(X_1,E_1)$ where $X_1 = \{x,y,z\}$ and $E_1 = \{\{x,y,z\}, \{x,y\}, \{y,z\}\}$, and $H_2=(X_2,E_2)$ where $X_2 = \{x,y,z\}$ and $E_2 = \{\{x,y,z\}, \{x,y\}\}$. Since we have $E_3 \preceq H_2 \preceq H_1 \preceq K_3$, it follows from Propositions \ref{props3}, \ref{k1E3}, \ref{3point} that $k_1(H_1) = k_1(H_2) = \frac{3}{2}$. This completes our characterization of all 3-point hypergraphs.
 
  \subsection{Cycles}\label{sec:cycle}
 Proposition \ref{prop2} tells us a diversity supported on a cycle is not $\ell_1$ embeddable except for special choices of edge weights. In this section we will show the diversity supported on any cycle can be embedded in $\ell_1$ with distortion no greater than 2. From Proposition 3.1 in \cite{GNRS}, we know the shortest path metric on any graph $G$ is isometrically embeddable into $\ell_1$ for all edge weightings if and only if $G$ excludes $K_{2,3}$ as a minor. The key observation is that all cycles are $K_{2,3}$ free, so we may assume the shortest path metric on any cycle $C_n$ embeds isometrically into $\ell_1$.
 
 \begin{theorem}\label{cycledist}
 	Let $C_n = (X,E)$ be a cycle with positive edge weighting $w$. The diversity $\delta$ supported on $C_n$ can be embedded in $\ell_1$ with distortion $\leq 2$.
 \end{theorem}
 
 \begin{proof}
 	Let $\phi \colon X \to \mathbb R^k $ be an embedding for the shortest path metric of $C_n$ into $\ell_1$. Then we show the following
 	\begin{equation}\label{expansion}
 		\max_{A \subseteq X} \frac{\delta_1(\phi(A))}{\delta(A)}=1
 	\end{equation}
 	\begin{equation}\label{contraction}
 		\max_{A \subseteq X} \frac{\delta(A)}{\delta_1(\phi(A))} \leq 2
 	\end{equation}
 	
 	Let $A \subseteq X$. There is an $x_1$ to $x_m$ path of minimum weight which covers $A$ where we relabel the vertices in $A$ in the order that they occur in the path so that $A \subseteq \{x_1,...,x_m\}$ and $\delta(A) = \sum_{i=1}^{m-1} d(x_i,x_{i+1}) \geq d(x_1,x_m).$ 
 	Then by Proposition \ref{props0},
 	\begin{align*}
 		\delta_1(\phi(A)) &\leq \frac{1}{2}\sum_{i=1}^{m-1} \delta_1(\{\phi(x_i)\} \cup \{\phi(x_{i+1})\}) + \frac{1}{2}\delta_1(\{\phi(x_m)\} \cup \{\phi(x_{1})\}) \\
 		&= \frac{1}{2}\sum_{i=1}^{m-1} d_1(\phi(x_i),\phi(x_{i+1})) + \frac{1}{2}d_1(\phi(x_m), \phi(x_{1})) \\
 		&= \frac{1}{2}\sum_{i=1}^{m-1} d(x_i,x_{i+1}) + \frac{1}{2}d(x_m,x_{1}) \\
 		&\leq \delta(A).
 	\end{align*}
 	This proves equation (\ref{expansion}). To show (\ref{contraction}), there are two cases to consider. First suppose $\delta(A) \leq \frac{1}{2} \sum_{i=1}^n w(e_i)$. It follows that
 	\begin{equation*}
 		\delta(A) = d(x_1,x_m) = d_1(\phi(x_1),\phi(x_m)) = \delta_1(\{\phi(x_1)\} \cup \{\phi(x_m)\}) \leq \delta_1(\phi(A))
 	\end{equation*}
 	Since $\delta(A) = \delta_1(\phi(A))$, inequality (\ref{contraction}) holds. On the other hand, assume $\delta(A) > \frac{1}{2} \sum_{i=1}^n w(e_i)$. Let $x \in A$. We want to show there is some $w \in A$ such that $d(x,w) \geq \frac{1}{2}\delta(A)$. For a contradiction, suppose $d(x,w) < \frac{1}{2} \delta(A)$ for all $w \in A$. Now let $y \in A$ be the furthest point clockwise from $x$. Let $z \in A$ be the furthest point counterclockwise from $x$. It follows there is a $y$ to $z$ path that covers $A$ with weight $d(y,x) + d(x,z) < \frac{1}{2} \delta(A) + \frac{1}{2} \delta(A) = \delta(A)$. This contradicts $\delta(A)$ being the minimum weight of all paths that cover $A$. So there is some $w \in A$ such that $d(x,w) \geq \frac{1}{2} \delta(A)$. Then by monotonicity, 
 	\begin{equation*}
 		\delta_1(\phi(A)) \geq \delta_1(\{\phi(x)\} \cup \{\phi(w)\}) = d_1(\phi(x),\phi(w)) = d(x,w) \geq \frac{1}{2} \delta(A)
 	\end{equation*}
 	So (\ref{contraction}) also holds in this case. Therefore $\phi$ embeds the diversity of $C_n$ into $\ell_1$ with distortion $\leq 2$.
 \end{proof}
 
 We can summarize our bounds for cycles with the chain
 
 \[\frac{4}{3} = k_1(C_3) \leq k_1(C_4) \leq \dots \leq k_1(C_n) \leq 2\]
 
 which holds for all $n \geq 3$.

 \section{Block Trees} \label{sec:Block}

In the case for graphs, it is known if each block (i.e., biconnected component) $G_i$ of a graph $G$ can be embedded into $\ell_1$ with distortion $D_i$, then $G$ can be embedded into $\ell_1$ with distortion $\max_i D_i$ \cite{GNRS}. In this section, we prove the diversity and hypergraph analogue of this observation which is if each block $H_i$ of a hypergraph $H$ can be embedded into $\ell_1$ with distortion $D_i$, then $H$ can be embedded into $\ell_1$ with distortion $\max_i D_i$. 

\begin{lemma}\label{kphi}
	Suppose $\phi \colon X \to \mathbb R^m$ embeds $(X,\delta)$ into $(\mathbb R^m, \delta_1)$ with distortion $c$. Then for any $k>0$, $k\phi$ has distortion $c$.
\end{lemma}

\begin{proof}
	$\phi$ has contraction
	\begin{equation*}
		c_1 = \max_{A \subseteq X} \frac{\delta(A)}{\delta_1(\phi(A))}
	\end{equation*}
	and expansion
	\begin{equation*}
		c_2 = \max_{A \subseteq X} \frac{\delta_1(\phi(A))}{\delta(A)}.
	\end{equation*}
	
	Notice that 
	\begin{align*}
		\delta_1(k\phi(A)) &= \sum_i \max_{a,b}\{|a_i-b_i| : a,b \in k\phi(A)\} \\
		& = k\sum_i \max_{a,b}\{|a_i-b_i| : a,b \in \phi(A)\} \\
		& = k\delta_1(\phi(A)).
	\end{align*}
	
	So $k\phi$ has contraction
	
	\begin{equation*}
		\max_{A \subseteq X} \frac{\delta(A)}{\delta_1(k\phi(A))} = \frac{c_1}{k}
	\end{equation*}
	
	and expansion
	\begin{equation*}
		\max_{A \subseteq X} \frac{\delta_1(k\phi(A))}{\delta(A)} = kc_2.
	\end{equation*}
	
	It follows $k\phi$ has distortion
	\begin{equation*}
		(\frac{c_1}{k}) (kc_2) = c_1c_2 = c
	\end{equation*}
\end{proof}

\begin{corollary}\label{contract}
	Suppose $\phi \colon X \to \mathbb R^m$ embeds $(X,\delta)$ into $(\mathbb R^m, \delta_1)$ with distortion $c$. Then there is an embedding $\psi$ with contraction equal to one and expansion equal to $c$
\end{corollary}

\begin{proof}
	Following the proof in Lemma \ref{kphi}, choose $k = c_1$. Now choose $\psi = k \phi$. It follows that $\psi$ has contraction 1 and expansion $c$.
\end{proof}

\begin{lemma}\label{7}
	Suppose $a,b,c,d,e,f >0$. Then $\frac{a}{b} \leq \frac{e}{f}$ and $\frac{c}{d} \leq \frac{e}{f}$ implies $\frac{a+c}{b+d} \leq \frac{e}{f}$.
\end{lemma}

\begin{proof}
	Since $\frac{a}{b} \leq \frac{e}{f}$, we have $a \leq b\frac{e}{f}$. Similarly, $\frac{c}{d} \leq \frac{e}{f}$ implies $c \leq d\frac{e}{f}$. It follows that $a + c \leq b\frac{e}{f} + d\frac{e}{f} = (b + d)\frac{e}{f}$. So $\frac{a+c}{b+d} \leq \frac{e}{f}$.
\end{proof}

\begin{lemma}\label{hyperunion}
	Let $H = H_1 \cup H_2$ be the union of two hypergraphs that have exactly one vertex in common. Then if each $H_i$ can be embedded into $\ell_1$ with distortion $k_1(H_i) \leq D_i$, then $H$ can be embedded into $\ell_1$ with distortion $k_1(H) \leq \max_i D_i$
\end{lemma}
  
\begin{proof}
	Let $H=(X,E)$, $H_1 = (X_1,E_1)$, $H_2 = (X_2,E_2)$ with $X_1 \cap X_2 = \{y\}$. Suppose $\phi_i \colon X_i \to \mathbb R^{m_i}$ is an $\ell_1$ embedding with distortion $D_i$ for $i=1,2$. By Corollary \ref{contract}, we may choose $\phi_i$ with contraction 
	\begin{equation*}
		\max_{A \subseteq X_i} \frac{\delta(A)}{\delta_1(\phi_i(A))} = 1
	\end{equation*}
	
	and expansion 
	\begin{equation*}
		D_i = \max_{A \subseteq X_i} \frac{\delta_1(\phi_i(A))}{\delta(A)}.
	\end{equation*}
	
	Without loss of generality, suppose $D_1 \geq D_2$. Define $\phi \colon X \to \mathbb R^{m_1 + m_2}$ by 
	\begin{center}
		for $j = 1,...,m_1$: $\phi(x)_j =  
		\begin{cases} 
			\phi_1(x)_j & \text{if $x \in X_1$} \\ 
			\phi_1(y)_j & \text{otherwise};
		\end{cases}$ \\
		
		for $j = m_1 + 1,...,m_1+m_2:$ $\phi(x)_j =  
		\begin{cases} 
			\phi_2(x)_j & \text{if $x \in X_2$} \\ 
			\phi_2(y)_j & \text{otherwise}.
		\end{cases}$
	\end{center} 
	
	First suppose $A$ is a subset of $X_1$ or $X_2$. Then $\frac{\delta(A)}{\delta_1(\phi(A))} \leq 1$ and $\frac{\delta_1(\phi(A))}{\delta(A)} \leq D_1$ are immediate. Otherwise there are $\alpha,\beta \in A$ such that $\alpha \in X_1 \setminus \{y\}$ and $\beta \in X_2 \setminus \{y\}$. Then we can partition $A$ into $A_1 \subseteq X_1$ and $A_2 \subseteq X_2$. Let $B_i = A_i \cup \{y\}$. Then since any sub-hypergraph induced by $E' \subseteq E$ which is connected and includes $A$ must have some $e_1 \in E_1$ and $e_2 \in E_2$ with $y \in e_1 \cap e_2$,
	
	\begin{align*}
		\delta(A_1 \cup A_2) &= \delta(B_1 \cup B_2) \\
		&= \delta(B_1)+\delta(B_2) \text{, since $E_1,E_2$ share no edges}.
	\end{align*}
	
	Next we show
	
	\begin{equation*}
		\delta_1(\phi(A_1 \cup A_2)) = \delta_1(\phi_1(B_1)) + \delta_1(\phi_2(B_2)).
	\end{equation*}
	
	Note that we can break up the left hand side as
	\begin{align*}
		\delta_1(\phi(A_1 \cup A_2)) &= \sum_{j=1}^{m_1} \max \{|a_j - b_j| : a,b \in \phi(A_1 \cup A_2)\} \\
		&+ \sum_{j=m_1+1}^{m_1+m_2} \max \{|a_j - b_j| : a,b \in \phi(A_1 \cup A_2)\}.
	\end{align*}
	
	Define the projection $\pi \colon \mathbb R^{m_1+m_2} \to \mathbb R^{m_1}$ by 
	\begin{equation*}
		\pi((x_1,\dots,x_{m_1},x_{m_1+1},\dots,x_{m_1+m_2})) = (x_1,\dots,x_{m_1}).
	\end{equation*}   Now let $\phi_\pi = \pi \circ \phi$. It follows that $\phi_\pi$ maps every point in $A_2$ to $\phi_1(y)$ and every point $x \in A_1$ to $\phi_1(x)$. It follows that $\phi_\pi(A_1 \cup A_2) = \phi_1(A_1 \cup \{y\}) = \phi_1(B_1)$. And so
	
	\begin{align*}
		\sum_{j=1}^{m_1} \max \{|a_j - b_j| : a,b \in \phi(A_1 \cup A_2)\} &= \sum_{j=1}^{m_1} \max \{|a_j - b_j| : a,b \in \phi_\pi(A_1 \cup A_2)\} \\
		&= \sum_{j=1}^{m_1} \max \{|a_j - b_j| : a,b \in \phi_1(B_1)\} \\
		&= \delta_1(\phi_1(B_1)).
	\end{align*} 
	
	 It can be shown by similar reasoning that
	 
	 \begin{align*}
	 	\sum_{j=m_1+1}^{m_1+m_2} \max \{|a_j - b_j| : a,b \in \phi(A_1 \cup A_2)\} = \delta_1(\phi_2(B_2)).
	 \end{align*} 
	 
	Then by applying Lemma \ref{7},
	
	\begin{equation*}
		\frac{\delta(A_1 \cup A_2)}{\delta_1(\phi(A_1 \cup A_2))} = \frac{\delta(B_1) + \delta(B_2)}{\delta_1(\phi_1(B_1))+\delta_1(\phi_2(B_2))} \leq \max_{i\in \{1,2\}} \max_{A \subseteq X_i} \frac{\delta(A)}{\delta_1(\phi_i(A))} = 1.
	\end{equation*}
	
	Similarly,
	
	\begin{equation*}
		\frac{\delta_1(\phi(A_1 \cup A_2))}{\delta(A_1 \cup A_2)} = \frac{\delta_1(\phi_1(B_1))+\delta_1(\phi_2(B_2))}{\delta(B_1) + \delta(B_2)} \leq \max_{i\in \{1,2\}} \max_{A \subseteq X_i} \frac{\delta_1(\phi_i(A))}{\delta(A)} = D_1.
	\end{equation*}
\end{proof}

Recall a standard characterization of blocks in graphs \cite{vishkin}.
Let $G=(V,E)$ be a graph. A cycle in $G$ is a walk $v_1,e_1, \dots , e_m, v_{m+1}$ such that $v_1 = v_{m+1}$ and no other vertex is repeated. Two edges $e_1,e_2\in E$ are said to be equivalent if $e_1=e_2$ or if there exists
a cycle in $G$ containing both $e_1$ and $e_2$.
This defines an equivalence relation on $E$, and the subgraphs induced by the
equivalence classes are precisely the blocks of $G$, i.e.\ the maximal
$2$-edge-connected subgraphs.

Following \cite{blocks}, these notions naturally extend to hypergraphs. In a hypergraph $H=(X,E)$, a cyclic chain is a walk $v_1,e_1,v_2,e_2,\dots,e_m,v_{m+1}$ such that $v_1 = v_{m+1}$ and no other vertex is repeated (repeated edges are allowed). Two hyperedges $e_1,e_2$ are said to be equivalent in $E$ if and only if $e_1 = e_2$ or there exists a cyclic chain containing both $e_1$ and $e_2$. A block of $H$ is an isolated vertex or a subhypergraph induced by the edge set of an equivalence class. 

The \emph{block-graph} of $H$, $bc(H)$, is the bipartite graph created as follows. Take as vertices the blocks of $H$ and the vertices in $X$ which are common vertices of two blocks. Two vertices of $bc(H)$ are adjacent if and only if one vertex corresponds to a block $B$ of $H$ and the other vertex is a common vertex $c \in B$.

\begin{lemma}\label{bloctree} 
	The block-graph $bc(H)$ of a connected hypergraph $H$ is a tree.
\end{lemma}

Lemma \ref{bloctree} is a restatement of Lemma 2.1 in \cite{blocks}. We now have everything needed to prove Theorem \ref{thm4}.
 
 \begin{theorem}\label{thm4}
 	If each block $H_i$ of a connected hypergraph $H$ can be embedded into $\ell_1$ with distortion $k_1(H_i) \leq D_i$, then $H$ can be embedded into $\ell_1$ with distortion $k_1(H) \leq \max_i D_i$.
 \end{theorem}
 
 \begin{proof} 
 	We use induction on the number of blocks in a connected hypergraph $H$. For our base case assume $H$ has just two blocks $H_1,H_2$ with distortions $D_1 \geq D_2$. By Lemma \ref{bloctree}, the block-graph of a connected hypergraph $H$ is a tree. So $H_1$ and $H_2$ must share exactly one vertex. Then by Lemma \ref{hyperunion}, $H$ has an $\ell_1$ embedding with distortion at most $D_1$. Now suppose the theorem is true for hypergraphs with $n-1$ blocks. Let $H$ be a connected hypergraph with $n$ blocks. Choose $H_n$ to be any block from $H$ that corresponds to a leaf in the block-graph of $H$. Now set $H^* = H_1 \cup H_2 \cup \dots \cup H_{n-1}$, so it is clear $H^*$ is connected with $n-1$ blocks and has distortion at most $D^* = \max_{i\in\{1,\dots,n-1\}} D_i$. Notice $H = H^* \cup H_n$, where  $H^*$ and $H_n$ share exactly one common vertex; otherwise, $H_n$ wouldn't be a leaf in the block-graph of $H$. So by Lemma \ref{hyperunion}, $H$ has distortion at most $\max(D^*,D_n)$.
 \end{proof}

 We end with the final observation for a connected hypergraph $H$ that its highest distorted block serves not just as an upper bound (Theorem \ref{thm4}), but also as a lower bound by noting each block of $H$ is a hypergraph minor and applying Proposition \ref{props3}. So we conclude for any connected hypergraph $H$ with blocks $H_i$ that
 \[k_1(H) = \max_i k_1(H_i).\]

\bibliographystyle{plain}
\bibliography{references}

\end{document}